\documentclass{article}
\usepackage[utf8]{inputenc}
\usepackage{graphicx} 

\usepackage{amsfonts}
\usepackage{mathtools}
\usepackage{amsmath, amsthm, amsopn, amssymb, microtype}
\usepackage{mathrsfs} 
\usepackage[all,cmtip]{xy}
\usepackage{enumerate, tikz, etoolbox, intcalc, caption, subcaption, afterpage}
\usepackage[english]{babel}
\usepackage{enumitem}
\usepackage{csquotes}

\usepackage[colorlinks=true,urlcolor=blue,pdfborder={0 0 0}]{hyperref}
\hypersetup{linkcolor=[rgb]{0.8,0,0}}
\hypersetup{citecolor=[rgb]{0,0.6,0}}
\usepackage[nameinlink]{cleveref}

\newtheorem{theorem}{Theorem}[section]
\newtheorem{definition}[theorem]{Definition}
\newtheorem{lemma}[theorem]{Lemma}
\newtheorem{corollary}[theorem]{Corollary}

\newtheorem{proposition}[theorem]{Proposition}
\newtheorem{remark}[theorem]{Remark}

\newtheorem{conjecture}[theorem]{Conjecture}

\usepackage[left=30mm, top=25mm, right=30mm, bottom=25mm]{geometry} 
\title{Relative virtual indicability of automorphism groups of free groups}
\author{Liam Hanany}
\date{\today}

\begin{document}

\maketitle
\begin{abstract}
For $n \geq 3,$ we prove that every map from a finite-index subgroup of $\mathrm{Aut}(F_n)$ to $\mathbb{Z}$ is trivial on the intersection with the inner automorphisms. For $n = 2$ such maps exist. Our proof does not rely on property $(T).$
\end{abstract}

\section{Introduction}
Let $F_n$ denote the free group of rank $n.$ Consider the groups $\mathrm{Aut}(F_n), \mathrm{Out}(F_n)$ of automorphisms and outer automorphisms of $F_n.$
\begin{definition}
    Let $\Gamma$ be a finitely generated group.
    \begin{enumerate}
        \item We say that $\Gamma$ is indicable if it maps onto $\mathbb{Z}.$ We say that $\Gamma$ is virtually indicable if it has a finite-index indicable subgroup.
        \item We say that $\Gamma$ is large if it has a finite-index subgroup that maps onto a non-abelian free group.
    \end{enumerate}
\end{definition}
Clearly large groups are also virtually indicable.

It is by now fully established in the literature which of the groups $\mathrm{Aut}(F_n), \mathrm{Out}(F_n)$ are large or virtually indicable.
For $n = 2,$ the group $\mathrm{Out}(F_2)$ is virtually free and therefore large, and therefore the same is true of $\mathrm{Aut}(F_2).$
For $n = 3,$ the group $\mathrm{Out}(F_3)$ was shown to be large by Grunewald--Lubotzky \cite[Corollary 1.3]{grunewald2009linear}, and therefore the same is true of $\mathrm{Aut}(F_3).$
By the works of Kaluba--Kielak--Nowak \cite{kaluba2021property} and Nitsche \cite{nitsche2020computer} the groups $\mathrm{Aut}(F_n), n \geq 4$ have property $(T),$ and therefore the same is also true of $\mathrm{Out}(F_n).$ In particular, they are not virtually indicable.

In this paper we wish to study a relative notion for a finitely generated group and a finitely generated normal subgroup.
\begin{definition}
    Let $\Lambda \lhd \Gamma$ be finitely generated groups.
    \begin{enumerate}
        \item We say that the pair $(\Lambda, \Gamma)$ is relatively virtually indicable if there is a finite-index subgroup $\Gamma_0 \leq \Gamma$ and a character $\phi: \Gamma_0 \to \mathbb{Z}$ such that $\phi(\Gamma_0 \cap \Lambda) \neq 0.$
        \item We say that the pair $(\Lambda, \Gamma)$ is relatively large if there is a finite-index subgroup $\Gamma_0 \leq \Gamma$ and a surjective map to a non-abelian free group $\phi: \Gamma_0 \to F$ such that $\phi(\Gamma_0 \cap \Lambda) \neq 1.$
    \end{enumerate}
\end{definition}
We note that in this finitely generated setting, whenever $\phi$ is a map exhibiting relative largeness of a pair $(\Lambda, \Gamma),$ then $\phi(\Gamma_0 \cap \Lambda)$ is a non-trivial finitely generated normal subgroup of $F,$ and is therefore of finite-index. In particular, if a pair of subgroups is relatively large, then it is also relatively virtually indicable.

The relative pair of subgroups we study in this paper is $(\mathrm{Inn}(F_n), \mathrm{Aut}(F_n)).$ Our main theorems are the following

\begin{theorem}
\label{AutF2 relatively large}
    $(\mathrm{Inn}(F_2), \mathrm{Aut}(F_2))$ is relatively large.
\end{theorem}

The proof of Theorem \ref{AutF2 relatively large} essentially already exists in the literature, and it has been used in proving the congruence subgroup property for $\mathrm{Aut}(F_2),$ most explicitly so in \cite[Lemma 2.4]{benezra2018congruence}.

\begin{theorem}
\label{AutF3 not relatively indicable}
    For $n \geq 3,$ $(\mathrm{Inn}(F_n), \mathrm{Aut}(F_n))$ is not relatively virtually indicable.
\end{theorem}

For $n = 3,$ Theorem \ref{AutF3 not relatively indicable} implies that any map exhibiting the largeness of $\mathrm{Aut}(F_3)$ factors through the corresponding finite-index subgroup of $\mathrm{Out}(F_3).$

Given a finite-index subgroup $\Gamma \leq \mathrm{Aut}(F_n)$ and a character $\Gamma \to \mathbb{Z},$ the restriction to the finite-index subgroup $\Gamma \cap \mathrm{Inn}(F_n) \leq \mathrm{Inn}(F_n)$ is a $\Gamma$-invariant first cohomology class. We will also use Theorem \ref{AutF3 not relatively indicable} to prove the stronger statement that no such non-trivial invariant cohomology class exists, see Proposition \ref{no invariant characters} below. A dual statement to Proposition \ref{no invariant characters} appears in the work of Farb--Hensel \cite{farb2017homology}. They prove that there is no rational homology class in a finite-index subgroup of $F_n$ that is preserved by a finite-index subgroup of $\mathrm{Aut}(F_n).$

We also remark that Theorem \ref{AutF3 not relatively indicable} for $n \geq 4$ follows from property $(T),$ but our proof does not rely on property $(T).$

\begin{remark}
    For surface groups, the statement that $(\mathrm{Inn}(\pi_1(\Sigma_g)), \mathrm{Aut}(\pi_1(\Sigma_g)))$ is not relatively virtually indicable is equivalent to the Putman-Wieland conjecture for $\Sigma_g.$ This follows from \cite[Lemma 3.1]{putman2013abelian}, \cite[Proposition 3.1]{morita1984characteristic}, see also the proof of \cite[Lemma 2.1]{kropholler2024virtual}.

    In particular, the pair is relatively virtually indicable for $g = 2$ by \cite[Theorem 1.3]{markovic2022unramified}, and is conjectured to not be relatively virtually indicable for $g \geq 3$ \cite[Conjecture 1.2]{putman2013abelian}

    In fact, in the case $g = 2,$ Markovi\' c proved the stronger statement that $(\mathrm{Inn}(\pi_1(\Sigma_2)), \mathrm{Aut}(\pi_1(\Sigma_2)))$ is relatively large \cite[Theorem 1.1, Theorem 1.2]{markovic2022unramified}.

    Recently, Fu disproved the Putman-Wieland conjecture in genus $3$ \cite{fu2026finiteness}. However, as far as the author is aware the question of relative largeness of the pair $(\mathrm{Inn}(\pi_1(\Sigma_3)), \mathrm{Aut}(\pi_1(\Sigma_3)))$ is still open.
\end{remark}

The proof of Theorem 1.4 is based on a homology generating result of Boggi--Putman--Salter \cite[Theorem D]{boggi2024generating}, proving that the homology of covers a surface is generated by elevations of curves lying within an embedded pair of pants. Applying this for the four-punctured sphere, $F_3 \simeq \pi_1(\Sigma_{0, 4})$, it follows that the homology of a finite-index subgroup of $F_3$ is generated by elements that lie within proper free factors. The main technical step in the proof is to prove that any virtual character vanishes on elements that lie within a proper free factor.

Theorem \ref{AutF3 not relatively indicable} suggests the following conjecture
\begin{conjecture}
    The pair $(\mathrm{Inn}(F_3), \mathrm{Aut}(F_3))$ satisfies relative property $(T).$
\end{conjecture}

\subsection*{Structure of the paper}
In $\S 2$ we prove Theorem \ref{AutF3 not relatively indicable}. In $\S 3$ we prove Theorem \ref{AutF2 relatively large}. In $\S 4$ we use cohomological methods to deduce Proposition \ref{no invariant characters}. In $\S 5$ we give some applications to the finite-dimensional representation theory of $\mathrm{Aut}(F_n),$ specifically in relation to the work of Formanek--Procesi \cite{formanek1992automorphism}.

\subsection*{AI disclosure}
As part of a different ongoing project the author asked ChatGPT to prove Theorem \ref{AutF3 not relatively indicable}. ChatGPT produced a complete proof of this fact.

After being advised that this result may be of independent interest, the author decided to write up the proof. This paper was written up by the author without the use of AI, in an attempt to improve the exposition.

\subsection*{Acknowledgements}
The author would like to thank Alon Dogon, Alex Lubotzky and Henry Wilton for motivation in pursuing this problem.

\noindent The author was supported by a C T Taylor Cambridge International Scholarship.

\section{Relative virtual indicability of $\mathrm{Aut}(F_n), n \geq 3$}
\label{Main Section}

Let $n \geq 3.$ Assume by contradiction that there is a finite-index subgroup $\Gamma \leq \mathrm{Aut}(F_n)$ with a non-trivial $\mathbb{Z}$-character. We may assume without loss of generality that $\Gamma$ is a normal finite-index subgroup. Let $N$ denote the kernel of the map $\Gamma \to \Gamma^{\mathrm{ab}} / \Gamma^{\mathrm{ab}}_{\mathrm{tors}}$ to the torsion-free part of the abelianization of $\Gamma.$ Then $N \leq \Gamma$ is characteristic, and therefore $N \lhd \mathrm{Aut}(F_n).$ The quotient $\mathrm{Aut}(F_n) / N$ is an infinite, finitely generated, virtually abelian group.

Denote by $G$ the finite group $G = \mathrm{Aut}(F_n) / \Gamma,$ and by $\Lambda$ the lattice $\Lambda = \Gamma /N \simeq \mathbb{Z}^k.$ Then we have an exact sequence
$$1 \to \Lambda \to \mathrm{Aut}(F_n) / N \to G \to 1.$$
Averaging an arbitrary inner product on $\mathbb{Z}^k$ via the $G$-action, we obtain a $G$-invariant inner product $(-, -)$ on the lattice $\Lambda.$ In particular, this inner product is invariant under the full conjugation action of $\mathrm{Aut}(F_n)$ on $\Lambda,$ which factors through the finite group $G.$ Denote $m = |G|,$ $\phi: \Gamma \to \Lambda$ the natural quotient map, and $\iota: F_n \overset{\simeq}{\to} \mathrm{Inn}(F_n)$ the natural isomorphism.

\begin{lemma}
\label{primitive power vanishing}
    Let $a \in F_n$ be a primitive element. Then $\phi(\iota_a^m) = 0.$
\end{lemma}

We note that this is not yet sufficient in obtaining a contradiction, as Malestein and Putman constructed examples of finite-index subgroups of free groups such that powers of primitives do not generate the $\mathbb{Q}$-homology of this subgroup \cite{malestein2019simple}. Klukowski constructed similar examples for closed surface groups \cite{klukowski2025simple}.

\begin{proof}
    Extend $a$ to a basis of $F_n,$ with the first three elements of this basis denoted $a, b, c.$ Let $\tau$ denote the automorphism of the free group given by $a \mapsto a, b \mapsto ba, c \mapsto ca^2$ and preserving every other basis element. Denote $t = \phi(\tau^m) \in \Lambda,$ and $u = \phi(\iota_a^m) \in \Lambda.$
    Then $\tau^m \cdot \iota_b \cdot \tau^{-m} = \iota_{ba^m}$ and therefore
    $$\iota_b^{-1} \cdot \tau^m \cdot \iota_b = \iota_a^m \cdot \tau^m.$$
    Similarly,
    $$\iota_c^{-1} \cdot \tau^m \cdot \iota_c = \iota_a^{2m} \cdot \tau^m.$$
    Therefore, if $\lVert \cdot \rVert$ is the norm corresponding to the conjugacy invariant inner product, then
    $$\lVert t \rVert = \lVert t + u \rVert = \lVert t + 2u \rVert.$$
    Therefore $u = 0$ as required.
\end{proof}

\begin{remark}
The proof of this lemma is very similar to Gersten's proof that the free-by-cyclic group $F_3 \rtimes_{\tau} \mathbb{Z}$ is not a $\mathrm{CAT}(0)$ group, see the proof of \cite[Proposition 2.1]{gersten1994automorphism}. It is also essentially \cite[Theorem 6.2]{button2016minimal}.
\end{remark}

\begin{proposition}
\label{vanishing on rank-2 free factors}
    Let $J \overset{\ast}{\leq} F_n$ denote a rank-$2$ free factor in $F_n.$ Let $w \in J_0 = J \cap \iota^{-1}(\mathrm{Inn}(F_n) \cap \Gamma).$ Then $\phi(\iota_w) = 0.$
\end{proposition}
\begin{proof}
    Let $a, b$ denote a basis of $J$. Extending this to a basis of $F_n,$ we let $c$ be another element of said basis. Let $\sigma$ denote the automorphism of the free group given by $a \mapsto a, b \mapsto b, c \mapsto cw$ and preserving every other basis element. Denote $s = \phi(\sigma^m) \in \Lambda,$ and $v = \phi(\iota_w^m) \in \Lambda.$
    Then $\sigma^m \cdot \iota_c \cdot \sigma^{-m} = \iota_{c w^m}$ and therefore
    $$\iota_c^{-1} \cdot \sigma^m \cdot \iota_c = \iota_w^m \cdot \sigma^m$$
    In particular, $\lVert s \rVert = \lVert s + v \rVert.$

    Consider the functional $\alpha: J_0 \to \mathbb{Q}$ given by $x \mapsto (\phi(\iota_x), s).$ The functional $\alpha$ is $J$-conjugation invariant, as the inner product is conjugation invariant, and $\sigma$ commutes with $\iota(J).$ Since $H^1(J_0, \mathbb{Q})^{J/J_0} = H^1(J, \mathbb{Q}),$ it follows that $\alpha$ extends to a functional $\alpha: J \to \mathbb{Q}.$
    Since $\alpha(a^m) = (\phi(\iota_a^m), s) = 0, \alpha(b^m) = (\phi(\iota_b^m), s) = 0$ by Lemma \ref{primitive power vanishing}, it follows that $\alpha = 0.$ In particular, $v, s$ are orthogonal, and as $\lVert s \rVert = \lVert s + v \rVert,$ this implies that $v = 0$ as required.
\end{proof}

\begin{remark}
    We also note the similarities of the proof of this proposition to the ideas in Formanek--Procesi's work \cite{formanek1992automorphism}. More specifically, the so called Formanek--Procesi non-linear poison subgroup of $\mathrm{Aut}(F_3)$ is an HNN extension of $F_2 \times F_2$ conjugating the second factor to the diagonal. This is exactly the conjugation relation used in the proof.
\end{remark}

We are now ready to use the Boggi--Putman--Salter result \cite[Theorem D', Theorem D, Remark 1.5]{boggi2024generating}:

\begin{theorem}
\label{Boggi-Putman-Salter Theorem}
Let $\Sigma$ denote a compact orientable surface, and let $\tilde{\Sigma} \to \Sigma$ be a finite cover. Let $H_1^{\mathrm{pant}}(\tilde{\Sigma}, \mathbb{Q}) \leq H_1(\tilde{\Sigma}, \mathbb{Q})$ denote the subspace generated by all elevations of curves that are contained in an embedded pair of pants in $\Sigma.$ Then
$$H_1^{\mathrm{pant}}(\tilde{\Sigma}, \mathbb{Q}) = H_1(\tilde{\Sigma}, \mathbb{Q})$$
\end{theorem}

\begin{proof}[Proof of Theorem \ref{AutF3 not relatively indicable}]
Assume that $\Gamma \lhd \mathrm{Aut}(F_n)$ is a finite-index subgroup with a non-trivial $\mathbb{Z}$-character, $\varphi: \Gamma \to \mathbb{Z}$. By Proposition \ref{vanishing on rank-2 free factors}, this character vanishes on every element lying in a rank-$2$ free factor of $F_n.$

Applying Theorem \ref{Boggi-Putman-Salter Theorem} for the $n + 1$-punctured sphere, any elevation of a curve contained in an embedded pair of pants is an element of the finite-index subgroup of $F_n$ contained in a rank-$2$ free factor. Therefore, by Proposition \ref{vanishing on rank-2 free factors}, it follows that $\varphi = 0.$
\end{proof}

\section{Relative largeness of $\mathrm{Aut}(F_2)$}

The proof of Theorem \ref{AutF2 relatively large} is based on an observation of Dyer--Formanek--Grossman \cite{dyer1982linearity} that the index-$2$ subgroup $\mathrm{Aut}^+(F_2) \leq \mathrm{Aut}(F_2)$ of automorphisms acting on the abelianization $\mathbb{Z}^2$ with determinant $1$, is isomorphic to the quotient $B_4 / Z(B_4)$ of the braid group $B_4$ by its center. We remind the reader that the braid group $B_n$ is given by the following group presentation
$$B_n = \left\langle \sigma_1, \dots, \sigma_{n-1} \middle| \begin{aligned} \ \sigma_i\sigma_{i+1}\sigma_i = \sigma_{i+1}\sigma_i\sigma_{i+1} \quad 1 \leq i \leq n - 2 \\ \sigma_i\sigma_j = \sigma_j\sigma_i \qquad \qquad \quad |i-j| \geq 2 \end{aligned}\right\rangle$$
We summarize the Dyer--Formanek--Grossman result in the following lemma
\begin{lemma}
\label{dyer-formanek-grossman}
    Let $F_2 = \langle x, y \rangle$
    There is a map $\phi: B_4 \to \mathrm{Aut}(F_2)$, with kernel the center $Z(B_4)$, and with image $\mathrm{Aut}^+(F_2)$. The map is given by
    $$\phi(\sigma_1) = (x, y) \mapsto (x, yx^{-1})$$
    $$\phi(\sigma_2) = (x, y) \mapsto (y, yx^{-1}y)$$
    $$\phi(\sigma_3) = (x, y) \mapsto (x, x^{-1}y)$$

    Moreover, if we let $\iota: F_2 \overset{\simeq}{\to} \mathrm{Inn}(F_2),$ then
    $$\phi(\sigma_1 \sigma_3^{-1}) = \iota(x)$$
    $$\phi(\sigma_2\sigma_1\sigma_3^{-1}\sigma_2^{-1}) = \iota(y).$$
\end{lemma}
\begin{proof}[Proof of Theorem \ref{AutF2 relatively large}]
    By Lemma \ref{dyer-formanek-grossman}, there is a map $\mathrm{Aut}^+(F_2) \to B_4/Z(B_4).$ Consider the subgroup $P_4 \leq B_4$ of pure braids. By the Birman exact sequence, there is a surjective strand-deleting map $P_4 \to P_3.$ We consider the map deleting the last strand.

    The group $P_3 \simeq F_2 \times \mathbb{Z}$, and is generated by $\sigma_1^2, \sigma_2^2, (\sigma_1\sigma_2)^3,$ with the last element generating the center. We consider the projection map $P_4 \to P_3 \to F_2,$ which is surjective. The center of $P_4$ is mapped to the center of $P_3,$ and is therefore killed by the composition $P_4 \to P_3 \to F_2.$ Hence, we obtain a map from a finite-index subgroup of $\mathrm{Aut}(F_2)$ to $F_2.$ It suffices to prove that the image of $\mathrm{Inn}(F_2)$ is non-trivial.

    Indeed, the element $(\sigma_1\sigma_3^{-1})^2 = \sigma_1^2 \sigma_3^{-2} \mapsto \sigma_1^2$ which is non-trivial under the map to $F_2.$
\end{proof}

\begin{remark}
    The map described in this proof proving that $(\mathrm{Inn}(F_2), \mathrm{Aut}(F_2))$ is relatively large can be seen to be the map $\pi$ appearing in \cite[Lemma 2.4]{benezra2018congruence} where it is described explicitly on the generators of the finite-index subgroup of $\mathrm{Inn}(F_2).$
\end{remark}

\section{Automorphism-invariant characters}
In this section we will prove the following strengthening of Theorem \ref{AutF3 not relatively indicable}

\begin{proposition}
\label{no invariant characters}
    Let $n \geq 3,$ and let $\Gamma \leq \mathrm{Aut}(F_n)$ be a finite-index subgroup. Denote $\Delta = \Gamma \cap \mathrm{Inn}(F_n) \lhd \Gamma.$ Let $\varphi: \Delta \to \mathbb{Q}$ be a rational character, and assume that $\varphi$ is $\Gamma$-invariant. Then $\varphi = 0.$
\end{proposition}
 The proof of this proposition will be by reducing back to the case of Theorem \ref{AutF3 not relatively indicable} using a cohomological computation. We will use the following cohomological property of $\mathrm{Aut}(F_n), \mathrm{Out}(F_n)$, see \cite[Lemma 5.7]{randalwilliams2018cohomology}
\begin{lemma}
\label{cohomological lemma}
    Let $M$ be a $\mathbb{Q}[\mathrm{Out}(F_n)]$-module. Then the maps
    $$H^d(\mathrm{Out}(F_n), M) \to H^d(\mathrm{Aut}(F_n), M)$$
    are (split-)injective for every $d$.
\end{lemma}
\begin{corollary}
\label{cohomological corollary}
    Let $\Gamma \lhd \mathrm{Aut}(F_n)$ be a finite-index normal subgroup. Denote $\Delta = \mathrm{Inn}(F_n) \cap \Gamma \lhd \Gamma.$ Then the map
    $$H^2(\Gamma/\Delta, \mathbb{Q}) \to H^2(\Gamma, \mathbb{Q})$$
    is injective.
\end{corollary}
\begin{proof}
    Denote $H = F_n / \Delta, G = \mathrm{Aut}(F_n) / \Gamma, Q = \mathrm{Out}(F_n) / (\Gamma/\Delta).$ Then we have the diagram
    \[
    \xymatrix{
        &
        1 \ar[d] &
        1 \ar[d] &
        1 \ar[d] &
        \\
        1 \ar[r] &
        \Delta \ar[r] \ar[d] &
        \Gamma \ar[r] \ar[d] &
        \Gamma/\Delta \ar[r] \ar[d] &
        1 \\
        1 \ar[r] &
        \mathrm{Inn}(F_n) \ar[r] \ar[d] &
        \mathrm{Aut}(F_n) \ar[r] \ar[d] &
        \mathrm{Out}(F_n) \ar[r] \ar[d] &
        1 \\
        1 \ar[r] &
        H \ar[r] \ar[d] &
        G \ar[r] \ar[d] &
        Q \ar[r] \ar[d] &
        1 \\
        &
        1 &
        1 &
        1
    }
    \]
    By Shapiro's Lemma,
    $$H^2(\Gamma/\Delta, \mathbb{Q}) = H^2(\mathrm{Out}(F_n), \mathrm{Ind}_{\Gamma/\Delta}^{\mathrm{Out}(F_n)}(\mathbb{Q})) = H^2(\mathrm{Out}(F_n), \mathbb{Q}[Q])$$
    $$H^2(\Gamma, \mathbb{Q}) = H^2(\mathrm{Aut}(F_n), \mathrm{Ind}_{\Gamma}^{\mathrm{Aut}(F_n)}(\mathbb{Q})) = H^2(\mathrm{Aut}(F_n), \mathbb{Q}[G])$$
    Thinking of $\mathbb{Q}[Q]$ as a $G$-module, there is a natural injective map of $G$-modules $\mathbb{Q}[Q] \to \mathbb{Q}[G],$ given by $1 \mapsto \sum_{h \in H} h$. By Maschke's theorem $\mathbb{Q}[Q]$ is a direct summand of $\mathbb{Q}[G].$ The $\mathrm{Aut}(F_n)$-actions on these two modules factor through $G,$ and therefore the same is true as $\mathrm{Aut}(F_n)$-modules.
    
    It now follows that the composition
    $$H^2(\mathrm{Out}(F_n), \mathbb{Q}[Q]) \to H^2(\mathrm{Aut}(F_n), \mathbb{Q}[Q]) \to H^2(\mathrm{Aut}(F_n), \mathbb{Q}[G])$$
    is injective, the first map by Lemma \ref{cohomological lemma}, and the second as a direct summand. The claim follows.
\end{proof}

\begin{proof}[Proof of Proposition \ref{no invariant characters}]
    Without loss of generality, we assume that $\Gamma \lhd \mathrm{Aut}(F_n).$
    Consider the five-term exact sequence associated to the Lyndon-Hochschild-Serre spectral sequence of $1 \to \Delta \to \Gamma \to \Gamma / \Delta \to 1,$ corresponding to the constant module $\mathbb{Q}$
    $$0 \to H^1(\Gamma/\Delta, \mathbb{Q}) \to H^1(\Gamma, \mathbb{Q}) \to H^1(\Delta, \mathbb{Q})^{\Gamma/\Delta} \to H^2(\Gamma / \Delta, \mathbb{Q}) \to H^2(\Gamma, \mathbb{Q}).$$
    By Corollary \ref{cohomological corollary}, the last map is injective. Therefore the map $H^1(\Gamma, \mathbb{Q}) \to H^1(\Delta, \mathbb{Q})^{\Gamma / \Delta}$ is surjective. Equivalently, every $\Gamma$-invariant rational character on $\Delta$ lifts to a rational character on $\Gamma.$

    Let $\varphi$ be a $\Gamma$-invariant rational character on $\Delta.$ Lift it to a rational character on $\Gamma.$ By Theorem \ref{AutF3 not relatively indicable}, $\varphi$ vanishes on $\Delta,$ as required.
\end{proof}

\section{Applications to representations}
In their seminal paper \cite{formanek1992automorphism}, Formanek and Procesi proved that the automorphism groups $\mathrm{Aut}(F_n), n \geq 3$ are not linear. For $n = 2,$ Dyer--Formanek--Grossman \cite{dyer1982linearity} proved that $\mathrm{Aut}(F_2)$ is linear if and only if the braid group $B_4$ is linear, and this was later resolved positively by Krammer and Bigelow \cite{krammer2000braid}, \cite{bigelow2001braid}. 

Formanek--Procesi proved the following stronger statement
\begin{theorem}
\label{Formanek-Procesi Theorem}
    Let $n \geq 3,$ and let $\rho: \mathrm{Aut}(F_n) \to \mathrm{GL}_d(K)$ be a linear representation over an arbitrary field $K.$ Let $F_{n-1} \overset{\ast}{\leq} F_n$ be a proper free factor, and let $\iota: F_n \overset{\simeq}{\longrightarrow} \mathrm{Inn}(F_n)$ be the natural isomorphism. Then the image $\rho(\iota(F_{n-1}))$ is virtually solvable.
\end{theorem}
Since non-abelian free groups are not virtually solvable, this immediately implies that $\mathrm{Aut}(F_n), n\geq 3$ is not linear.

Throughout the section we will fix the notation $\iota$ for the natural isomorphism $F_n \overset{\simeq}{\longrightarrow} \mathrm{Inn}(F_n).$

A natural extension of this theorem was suggested by Formanek--Zelmanov and Lubotzky, see \cite[Conjecture 5.1]{gelander2024actions}
\begin{conjecture}
    Let $n \geq 3,$ and let $\rho: \mathrm{Aut}(F_n) \to \mathrm{GL}_d(\mathbb{C})$ be a linear representation. Then the image $\rho(\iota(F_n))$ is virtually solvable.
\end{conjecture}

Whether or not one believes this conjecture, our results have the following corollaries
\begin{corollary}
\label{nilpotence given solvability}
    Let $n \geq 3,$ and let $\rho: \mathrm{Aut}(F_n) \to \mathrm{GL}_d(K)$ be a linear representation over an arbitrary characteristic zero field $K.$ Assume that the image $\rho(\iota(F_n))$ is virtually solvable. Then $\rho(\iota(F_n))$ is virtually unipotent.
\end{corollary}
\begin{corollary}
\label{nilpotence on free factor}
    Let $n \geq 4,$ and let $\rho: \mathrm{Aut}(F_n) \to \mathrm{GL}_d(K)$ be a linear representation over an arbitrary characteristic zero field $K.$ Let $F_{n-1} \overset{\ast}{\leq} F_n$ be a proper free factor. Then the image $\rho(\iota(F_{n-1}))$ is virtually unipotent.
\end{corollary}
We note the similar results recently obtained by Avni--Gelander \cite[Corollary 5.4]{avni2026cosets}

\begin{remark}
    Both results are likely still true in positive characteristic, but require a more delicate argument involving the structure of reductive algebraic groups in positive chracteristic. For the sake of readability, this issue will not discussed in this paper, but a very similar proof is likely to work.
\end{remark}

The proof of Corollary \ref{nilpotence on free factor} uses the result of Formanek--Procesi, but does not rely on property $(T)$ for $\mathrm{Aut}(F_n), n \geq 4.$

\begin{proof}[Proof of Corollary \ref{nilpotence given solvability}]
Let $G \leq \mathrm{GL}_d$ denote the Zariski-closure of $\rho(\mathrm{Aut}(F_n))$, and let $H \lhd G$ denote the Zariski-closure of $\rho(\iota(F_n))$. Let $R_u(G)$ denote the unipotent radical of $G.$ Quotienting out by $R_u(G),$ the image $\bar{G} = G / R_u(G)$ is a reductive algebraic group, and $\bar{H} = HR_u(G) / R_u(G)$ is a normal virtually solvable subgroup.

For every algebraic group $K$, let $K^\circ$ denote the connected component of the identity in $K.$ Then $\bar{H}^\circ$ is a normal connected virtually solvable subgroup of the connected reductive group $\bar{G}^\circ$, and is therefore central in $\bar{G}^\circ$, by \cite[$\S 14.2$]{Borel1991linear}. Moreover, the map $Z(\bar{G}^\circ)^\circ \to (\bar{G}^\circ)^{\mathrm{ab}}$ has finite-kernel (again by \cite[$\S 14.2$]{Borel1991linear}).

If $\bar{H}$ is infinite, then $\bar{G}^\circ$ has infinite abelianization. In particular, there is a map from a finite-index subgroup of $\mathrm{Aut}(F_n)$ to a connected abelian algebraic group with Zariski-dense image, and such that $\mathrm{Inn}(F_n)$ has infinite image. As $\mathrm{Inn}(F_n), \mathrm{Aut}(F_n)$ are finitely generated, their images in this group are both finitely generated abelian, and therefore we can find a quotient map to $\mathbb{Z}$ which is non-zero on $\mathrm{Inn}(F_n),$ in contradiction to Theorem \ref{AutF3 not relatively indicable}.

Therefore, $\bar{H}$ is finite, and hence a finite-index subgroup of $\mathrm{Inn}(F_n)$ is mapped into the unipotent radical of $G.$ In particular, the image $\rho(\iota(F_n))$ is virtually unipotent, as required.
\end{proof}

\begin{proof}[Proof of Corollary \ref{nilpotence on free factor}]
By Theorem \ref{Formanek-Procesi Theorem}, the image $\rho(\iota(F_{n-1}))$ is virtually solvable. Assume by contradiction that it is not virtually unipotent. 

Consider the subgroup $A = \iota(F_{n-1}) \rtimes \mathrm{Aut}(F_{n-1}) \leq \mathrm{Aut}(F_n),$ with $\mathrm{Aut}(F_{n-1}) \leq \mathrm{Aut}(F_n)$ the subgroup acting trivially on the last basis element. Restricting the representation $\rho$ to $A$ and applying the same argument as in Corollary \ref{nilpotence given solvability}, we get a map from a finite-index subgroup of $A$ to $\mathbb{Z}$ that is non-zero on the intersection with $\iota(F_{n-1}).$ Therefore this is a character on a finite-index subgroup of $F_{n-1}$ that is invariant under a finite-index subgroup of $\mathrm{Aut}(F_{n-1})$. This contradicts Proposition \ref{no invariant characters}.
\end{proof}

\begin{remark}
Corollary \ref{nilpotence on free factor} reproves the Platonov--Potapchik Theorem \cite[Theorem 3.1]{platonov2001combinatorial} that the images under representations of $\mathrm{Aut}(F_n)$ of primitive elements in $\mathrm{Inn}(F_n)$ are virtually unipotent, in the special case that $n \geq 4.$
\end{remark}

\appendix
\section{Representations of $\mathrm{Aut}(F_3)$}
In this appendix we will prove that Corollary \ref{nilpotence on free factor} also holds in $\mathrm{Aut}(F_3).$ The proof will be a combination of the ideas in the previous sections, and some of the ideas from the proofs in \cite{formanek1992automorphism}.

\begin{theorem}
\label{AutF3 free factor virtual nilpotence}
    Let $\rho: \mathrm{Aut}(F_3) \to \mathrm{GL}_d(\mathbb{C})$ be a linear representation. Let $F_2 \overset{\ast}{\leq} F_3$ be a proper free factor. Let $\iota: F_3 \overset{\simeq}{\longrightarrow} \mathrm{Inn}(F_3)$ be the natural isomorphism. Then the image $\rho(\iota(F_2))$ is virtually unipotent.
\end{theorem}

Denote $F_3 = \langle a, b, c \rangle$ and assume without loss of generality that $F_2 = \langle a, b \rangle.$ Consider the subgroup $A = F_2 \times F_2 \leq \mathrm{Aut}(F_3),$ the first factor being the inner automorphisms, and the second factor the right multiplication of the remaining basis element, i.e. $\tau_w: a, b, c \mapsto a, b, c\cdot w.$

Choose a finite-index subgroup $B \leq A,$ such that the Zariski-closure of the images $\rho(B), \rho(\tau(F_2) \cap B)$ is connected, and the Zariski-closure of the image $\rho(\iota(F_2) \cap B)$ is solvable and connected. Moving to a further finite-index subgroup, we may assume that $B$ has the form $K \times K$ for some finite-index subgroup $K \leq F_2.$

As in the proof of \cite[Theorem 4]{formanek1992automorphism} we consider a Jordan-H\H older decomposition of the representation $\rho|_B,$ into an upper block-triangular form. Each diagonal block is an irreducible representation of $B.$ An irreducible representation of a product of two groups is a tensor of irreducible representations of the two factors. Denote these representations by $(V_i \otimes W_i)_{i=1}^m.$

Repeating the proof of \cite[Corollary 3]{formanek1992automorphism}, we see that the representations $V_i$ have abelian diagonalisable image. Indeed, the Zariski-closure is solvable and connected, and as the representation is irreducible, the unipotent radical must act trivially. An irreducible representation with abelian image is one-dimensional, so $\mathrm{dim}(V_i) = 1$ for every $i.$ We summarize all of this in the following lemma

\begin{lemma}
    Let $\rho: \mathrm{Aut}(F_3) \to \mathrm{GL}_d(\mathbb{C})$ be a finite-dimensional representation.
    Consider the subgroup $F_2 \times F_2 \simeq A \leq \mathrm{Aut}(F_3)$, given by
    $$(w, 1) \mapsto \iota_w,\ (1, w) \mapsto \tau_w,$$
    where $\iota_w$ is conjugation-by-$w$, and $\tau_w: a,b ,c \mapsto a, b, c \cdot w.$
    Then there is a finite-index subgroup $K \leq F_2$ and tensor-representations $\rho_i: K \times K \to \mathrm{GL}(V_i \otimes W_i),\ 1 \leq i \leq m$ such that the restriction of $\rho$ to $K \times K$ is conjugate to the following block upper-triangular form
    $$
    \begin{pmatrix}
        \rho_1 &
        \ast &
        \dots &
        \ast \\
        0 &
        \rho_2 &
        \ddots &
        \vdots \\
        \vdots &
        \ddots &
        \ddots &
        \ast \\
        0 &
        \dots &
        0 &
        \rho_m
    \end{pmatrix}
    $$
    Further, the representations $V_i, W_i$ are irreducible representations of $K$ with connected Zariski-closure, and $\forall i, \ \mathrm{dim}(V_i) = 1.$
\end{lemma}

We consider the semi-simplification of the representation $\rho|_{K \times K}.$ This is equivalent to dividing this representation by its unipotent radical as in the proof of Corollary \ref{nilpotence given solvability}. We get a representation $\bar{\rho}: K \times K \to \prod \mathrm{GL}(V_i \otimes W_i).$ The element $\iota_c$ conjugates the diagonal $\Delta F_2 \leq A$ to $1 \times F_2.$ In particular, it induces an isomorphism of the induced representations $\rho|_{\Delta K}, \rho|_{1 \times K}$. Dividing by the unipotent radicals, we obtain an isomorphism of the semi-simplifications $\bar{\rho}|_{\Delta K}, \bar{\rho}|_{1 \times K}.$

We also note that the representations $W_i$ of $K$ are all irreducible, and therefore so are the representations $V_i \otimes W_i$ of $\Delta K, 1 \times K,$ since $V_i$ is $1$-dimensional.

\begin{lemma}
\label{permutation lemma}
    Let $G$ be a group, and let $\rho_1: G \to \mathrm{GL}(U^{(1)}), \rho_2: G \to \mathrm{GL}(U^{(2)})$ be finite-dimensional semi-simple linear representations of $G$, and $U^{(j)} = \bigoplus_{i=1}^{m_j} U_i^{(j)}$ the decompositions of $U^{(j)}$ into irreducible components. Let
    $$\varphi_j: G \to \prod_{i=1}^{m_j} \mathrm{GL}(U_i^{(j)}) \overset{\mathrm{det}}{\longrightarrow}(\mathbb{C}^{\times})^{m_j}$$ denote the determinants maps.
    Let $\alpha: G \to G$ be an automorphism. Assume that $\rho_1, \rho_2 \circ \alpha$ are equivalent representations of $G.$
    Then $m_1 = m_2$, and there is a permutation $\sigma_\alpha \in S_{m_1},$ such that
    $$\sigma_\alpha(\varphi(g)) = \varphi(\alpha(g))$$
    for every $g \in G,$ where $S_{m_1}$ acts on $(\mathbb{C}^\times)^{m_1}$ by permuting the coordinates.
\end{lemma}

\begin{proof}
    The representations $\rho_1, \rho_2 \circ \alpha$ are isomorphic semisimple $G$-representations. In particular, the two multisets of irreducible representations appearing in each is the same. Let $\sigma_\alpha$ be a re-ordering of the irreducible representations pairwise identifying them. It follows that the determinants of the images of any element $g \in G$ under these representations are the same after this identification.
\end{proof}

Consider the determinants map $K \times K \overset{\bar{\rho}}{\longrightarrow} \prod_{i=1}^m \mathrm{GL}(V_i \otimes W_i) \overset{\mathrm{det}}{\longrightarrow} (\mathbb{C}^\times)^m.$ The group $K \times K$ is finitely generated, and so there are finitely many elements appearing as coordinates in $\mathbb{C}^\times$ for the image of this finite set of generators. Consider the finitely-generated subgroup $\tilde{\Lambda} \leq \mathbb{C}^\times$ generated by all of these elements, and let $\Lambda = \tilde{\Lambda} / \tilde{\Lambda}_{\mathrm{tors}}.$ We obtain a map $\varphi: K \times K \to \Lambda^m.$

\begin{proposition}
\label{Killing the semi-simplification}
$\varphi(K \times 1) = 0.$
\end{proposition}
Once we have proved this proposition, it will follow that the image under $\bar{\rho}$ of the inner automorphisms $\iota(F_2)$ is finite, and therefore the image under $\rho$ is virtually unipotent. 

\begin{proof}[Proof of Proposition \ref{Killing the semi-simplification}]
Since the abelian group $\Lambda$ is torsion-free, we may pass to a further finite-index subgroup of $K$ and assume without loss of generality that $K \lhd F_2.$ Denote $G = (F_2 \times F_2) / (K \times K).$

As in Section $\S$\ref{Main Section}, choose an inner product on the lattice $\Lambda^m.$ Average this inner product with respect to the finite group $S_m$ of permutations of the coordinates of $\Lambda^m.$ In particular, the conjugation by an element of $F_2 \times F_2$ preserves the inner product by Lemma \ref{permutation lemma}.

Conjugation by $\iota_c$ induces an isomorphism of the representations $\rho|_{\Delta K}, \rho|_{1 \times K},$ and therefore an isomorphism of their semi-simplifications. Fix $w \in K.$ By Lemma \ref{permutation lemma}, $\varphi(\tau_w), \varphi(\iota_w \cdot \tau_w)$ are equal up to a permutation of the coordinates. Denote $s = \varphi(\tau_w), v = \varphi(\iota_w).$ Then $\lVert s \rVert = \lVert s + v \rVert.$

As in the proof of Proposition \ref{vanishing on rank-2 free factors}, consider the functional $\alpha: K \to \mathbb{Q}$ given by $x \mapsto (\varphi(\iota_x), s).$ This functional is $F_2$-conjugation invariant. Indeed, for $g \in F_2,$ let $\sigma_g \in S_m$ denote the permutation from Lemma \ref{permutation lemma} corresponding to conjugation by $(g, 1).$ Then $\sigma_g(s) = \sigma_g(\varphi(\tau_w)) = \varphi((g, 1) \cdot \tau_w \cdot (g^{-1}, 1)) = \varphi(\tau_w) = s.$ It follows that $\alpha$ is induced by a character $F_2 \to \mathbb{Q}.$

Let $M = |G|.$ By Platonov-Potapchik's Theorem \cite[Theorem 3.1]{platonov2001combinatorial}, the matrices $\rho(\iota_a), \rho(\iota_b)$ both have eigenvalues that are roots of unity. Therefore, the images $\varphi(\iota_a^M) = \varphi(\iota_b^M) = 0,$ and therefore $\alpha(a^M)=\alpha(b^M) = 0.$ It follows that $\alpha(a) = \alpha(b) = 0,$ and therefore $\alpha = 0,$ so $(s, v) = 0.$ Hence $v = 0,$ as required. 
\end{proof}

\footnotesize
\bibliographystyle{alpha}
\bibliography{bibli}
\vspace{0.5cm}

\vspace{0.5cm}

\noindent{\textsc{DPMMS, Centre for Mathematical Sciences, Wilberforce Road, Cambridge, CB3 0WB, UK}}

\noindent{\textit{Email address:} \texttt{lh917@cam.ac.uk}}

\end{document}